\documentclass[11pt,a4paper]{article}

\usepackage{amsmath,amssymb,amsfonts,amsthm}
\usepackage{lineno,mathtools,graphicx}
\usepackage{tikz}
\usepackage{chngcntr,apptools,appendix}
\usepackage[hidelinks]{hyperref}

\AddToHook{cmd/appendix/before}{%
  \setcounter{equation}{0}%
  \setcounter{theorem}{0}%
}

\theoremstyle{plain}

\newcommand{\carouselOrder}{%
\begin{tikzpicture}[
  vertex/.style={circle,draw=black!80,fill=white,inner sep=0pt,
    minimum size=16pt,font=\footnotesize},
  marked/.style={vertex,fill=black!70,text=white},
  triple/.style={circle,draw=black,fill=white,inner sep=0pt,minimum size=20pt,line width=1.1pt},
  arcstyle/.style={->,>=stealth,draw=black!45,line width=.35pt}]
\begin{scope}[xshift=-4.15cm]
  \foreach \i in {0,...,12}
    \node[vertex] (L\i) at ({90-360*\i/13}:2.8) {\i};
  \foreach \i in {1,8,2}{
    \node[triple] (L\i) at ({90-360*\i/13}:2.8) {};
    \node[vertex] at (L\i) {\i};
  }
  \foreach \i in {0,3,6,8,11}
    \node[marked] at (L\i) {\i};
  \foreach \i in {0,...,12}{
    \foreach \step in {1,...,6}{
      \pgfmathtruncatemacro{\dest}{mod(\i+\step,13)}
      \ifnum\step=1
        \draw[arcstyle,bend left=8,draw=black!80] (L\i) to (L\dest);
      \else
        \draw[arcstyle,bend right=3] (L\i) to (L\dest);
      \fi
    }
  }
  \node at (0,-3.45) {$\phi^{-1}(B)=\{0,3,6,8,11\}$};
\end{scope}
\draw[->,>=stealth,thick] (-.88,0) -- (.88,0)
  node[midway,above=3pt,font=\small] {$\phi(i)=2i$}
  node[midway,below=2pt,font=\footnotesize] {$(\bmod\,13)$};
\begin{scope}[xshift=4.15cm]
  \draw[black!65] (0,0) circle[radius=2.8cm];
  \foreach \i in {2,3,4}
    \node[triple] at ({90-360*\i/13}:2.8) {};
  \foreach \i in {0,...,12}
    \node[vertex] (R\i) at ({90-360*\i/13}:2.8) {\i};
  \foreach \i in {0,3,6,9,12}
    \node[marked] at (R\i) {\i};
  \node at (0,-3.45) {$B=\{0,3,6,9,12\}$};
\end{scope}
\end{tikzpicture}}

\newtheorem{theorem}{Theorem}
\newtheorem{lemma}[theorem]{Lemma}
\newtheorem{corollary}[theorem]{Corollary}
\newtheorem{proposition}[theorem]{Proposition}

\newtheorem{observation}[theorem]{Observation}

\theoremstyle{definition}

\theoremstyle{remark}

\newcommand{\Z}{{\mathbb Z}}

\title{\sc Resolving Sets in Carousel Tournaments\\ and Dominating Sets in Cycles}
\author{Antoni Lozano\thanks{Email: {\small\tt antoni.lozano@upc.edu}. Supported by grant  PID2023-150725NB-I00 funded by MICIU/AEI/10.13039/501100011033, and by UPC under grant AGRUPS-2025}, Theresa Migler \\
}

\date{}

\begin{document}
\maketitle

\begin{abstract}
For odd $n\geq 3$, the carousel tournament $R_n$ has vertex set
$\Z_n$, with an arc from each vertex to the next $\lfloor n/2\rfloor$
vertices in cyclic order. A set of vertices resolves a digraph if
every pair of distinct vertices has different directed distances
from some vertex in the set. We prove that $S$ resolves $R_n$ if
and only if its image under $i\mapsto 2i\bmod n$ dominates the
undirected cycle $C_n$. This correspondence gives the metric
dimension of $R_n$, namely $\lceil n/3\rceil$, and the exact number
of its metric bases. By identifying the resolving polynomial of $R_n$
with the domination polynomial of $C_n$, we show that for $n\geq 5$
the total number of resolving sets is the nearest integer to
$\alpha^n$, where $\alpha$ is the tribonacci constant.
We also show that the only resolving sets of $R_n$ that fail to
dominate $R_n$ are the out-neighbourhoods of its vertices.


\end{abstract}

\section{Introduction}
A \emph{tournament} is an orientation of a complete graph.
For a vertex $v$ of a digraph, let $N^+(v)=\{u:v\to u\}$ and
$N^-(v)=\{u:u\to v\}$ denote its out- and in-neighbourhoods,
respectively, where $u\to v$ denotes an arc from $u$ to $v$.
A tournament is \emph{regular} if all its vertices have the same
out-degree. For every odd integer $n=2k+1\geq 3$, the
\emph{carousel tournament} $R_n$ has vertex set $\Z_n$, with
$i\to j$ if and only if $j-i\in\{1,\ldots,k\}$ in $\Z_n$.
Thus each vertex has the next $k$ vertices in the cyclic order
$0,1,\ldots,n-1$ as its out-neighbours, so $R_n$ is regular.

In a digraph $D$, the distance $d(u,v)$ is the length of a shortest
directed path from $u$ to $v$. Following~\cite{BMCN}, we set
$d(u,v)=\infty$ if no such path exists. A vertex $w$ \emph{resolves}
a pair of distinct vertices $u,v$ if $d(w,u)\ne d(w,v)$.
A set $S\subseteq V(D)$ resolves a pair if some vertex in $S$
resolves it. If $S$ resolves every pair in $V(D)$, we say that $S$
\emph{resolves} $D$ and call it a \emph{resolving set} for $D$.
The \emph{metric dimension} $\dim(D)$ is the minimum cardinality
of a resolving set for $D$. A resolving set of this cardinality
is a \emph{metric basis} of $D$. Since $d(u,u)=0$ and $d(u,v)\ne 0$
for $v\ne u$, it suffices to check pairs outside $S$.

A set $S\subseteq V(D)$ is a \emph{locating set} if
$N^-(u)\cap S\ne N^-(v)\cap S$ for all distinct $u,v\notin S$~\cite{BBLP,FHP}.
In tournaments, locating sets are also known as \emph{anchors}~\cite{KNR}.

Every locating set is a resolving set. Indeed, some $w\in S$ points
to exactly one of $u,v$, so one of $d(w,u)$ and $d(w,v)$ is one
and the other is greater than one or infinite.
Thus, by allowing infinite distances, we can dispense with
the strong connectivity assumption in~\cite[Corollary~12]{L}.
Since every tournament of order $n$ has a locating set of
size at most $\lfloor n/2\rfloor$~\cite[Theorem~10]{L},
we obtain the following.

\begin{observation}
For every tournament $T$ of order $n$,
$\dim(T)\leq\lfloor n/2\rfloor$.
\end{observation}

In a regular tournament, every arc belongs to a directed triangle~\cite{A}, so the distance between any two distinct vertices is either one or two. Consequently, a vertex $w$
distinct from $u$ and $v$ resolves them if and only if
$u\to w\to v$ or $v\to w\to u$.
Thus, in regular tournaments, locating sets and resolving
sets coincide (see also~\cite[Proposition~13]{L}).

We relate resolving sets in $R_n$ to dominating sets in the
undirected cycle $C_n$ on $\Z_n$, where each vertex $i$ is adjacent
to $i-1$ and $i+1$. A set $S$ \emph{dominates} an undirected graph $G$
if every vertex outside $S$ has a neighbour in $S$. In a digraph,
we require an in-neighbour, i.e., $N^-(v)\cap S\ne\varnothing$ for
all $v\notin S$. The \emph{domination number} $\gamma(G)$ is the
minimum size of a \emph{dominating set} of $G$.

The link between the two problems is a change of cyclic order.
Touati et al.~\cite[Proposition~4.4]{TCMS} used an auxiliary cycle
to study identifying codes in carousel tournaments. In their setting,
distinguishing consecutive vertices requires meeting each edge of
the auxiliary cycle. In Section~\ref{sec:main}, we show that
resolving $R_n$ is equivalent to meeting every closed neighbourhood
of that cycle.

In Section~\ref{sec:consequences}, we use the resulting bijection
to determine the metric dimension of $R_n$, count its metric bases
and show that its resolving polynomial equals the domination
polynomial of $C_n$. We identify this common polynomial with a
Lucas-type polynomial of order three and use its value at $1$
to count all resolving sets of $R_n$.
Finally, in Section~\ref{sec:ld}, we characterize the locating sets
of $R_n$ that are also dominating and determine the location-domination
number of $R_n$.

\section{Main Result}\label{sec:main}

Throughout this section, let \(n=2k+1\geq 3\). Vertex labels are interpreted modulo \(n\). For distinct vertices $i,j$ of $R_n$, let $S_n(i,j)$ denote the set of vertices other than $i$ and $j$ that resolve them. Since $R_n$ is regular, a vertex $w$ belongs to $S_n(i,j)$ if and only if $i\to w\to j$ or $j\to w\to i$.

\begin{lemma}\label{lemma1}
For every $i\in\Z_n$, $S_n(i,i+1)=\{i+k+1\}$.
\end{lemma}
\begin{proof}
Moving from $i$ to $i+1$ shifts the block of $k$ out-neighbours
one step forward in the cyclic order. Thus
\[
    N^+(i+1)=\bigl(N^+(i)\setminus\{i+1\}\bigr)\cup\{i+k+1\}.
\]
Thus $i+k+1$ is the only vertex outside $\{i,i+1\}$ that belongs
to exactly one of the two out-neighbourhoods, as required.
\end{proof}

\begin{lemma}\label{lemma2}
A set $S\subseteq\Z_n$ resolves $R_n$ if and only if it
resolves $i$ and $i+1$ for every $i\in\Z_n$.
\end{lemma}
\begin{proof}
Only sufficiency needs proof. Suppose that $S$ resolves
$i$ and $i+1$ for every $i\in\Z_n$. Let $i,j\notin S$ be
two distinct non-consecutive vertices. Interchanging $i$
and $j$ if necessary, write $j=i+t$ with $2\leq t\leq k$.

If $i+1\in S$, then $i\to i+1\to j$. Otherwise, since $S$
resolves $i$ and $i+1$, Lemma~\ref{lemma1} gives
$i+k+1\in S$. Since $(i+k+1)-j=k+1-t$ lies between $1$ and $k-1$
and $i-(i+k+1)\equiv k\pmod n$, we have $j\to i+k+1\to i$. Thus in either case $S$ contains
a vertex of $S_n(i,j)$.
\end{proof}

Doubling the labels makes the three vertices that resolve $i$ and
$i+1$ consecutive.

\begin{theorem}\label{thm:carousel}
For odd $n\geq 3$, let $\phi\colon\Z_n\to\Z_n$ be given by $\phi(i)=2i$.
A set $S\subseteq\Z_n$ resolves $R_n$ if and only if $\phi(S)$
dominates $C_n$.
\end{theorem}
\begin{proof}
By Lemmas~\ref{lemma1} and~\ref{lemma2}, $S$ resolves $R_n$ if and only if it meets
$\{i,i+k+1,i+1\}$ for every $i\in\Z_n$.
Since $n$ is odd, $\phi$ is a bijection. As $2(k+1)\equiv1\pmod n$,
\[
    \phi(\{i,i+k+1,i+1\})=\{2i,2i+1,2i+2\}.
\]

\begin{figure}[t]
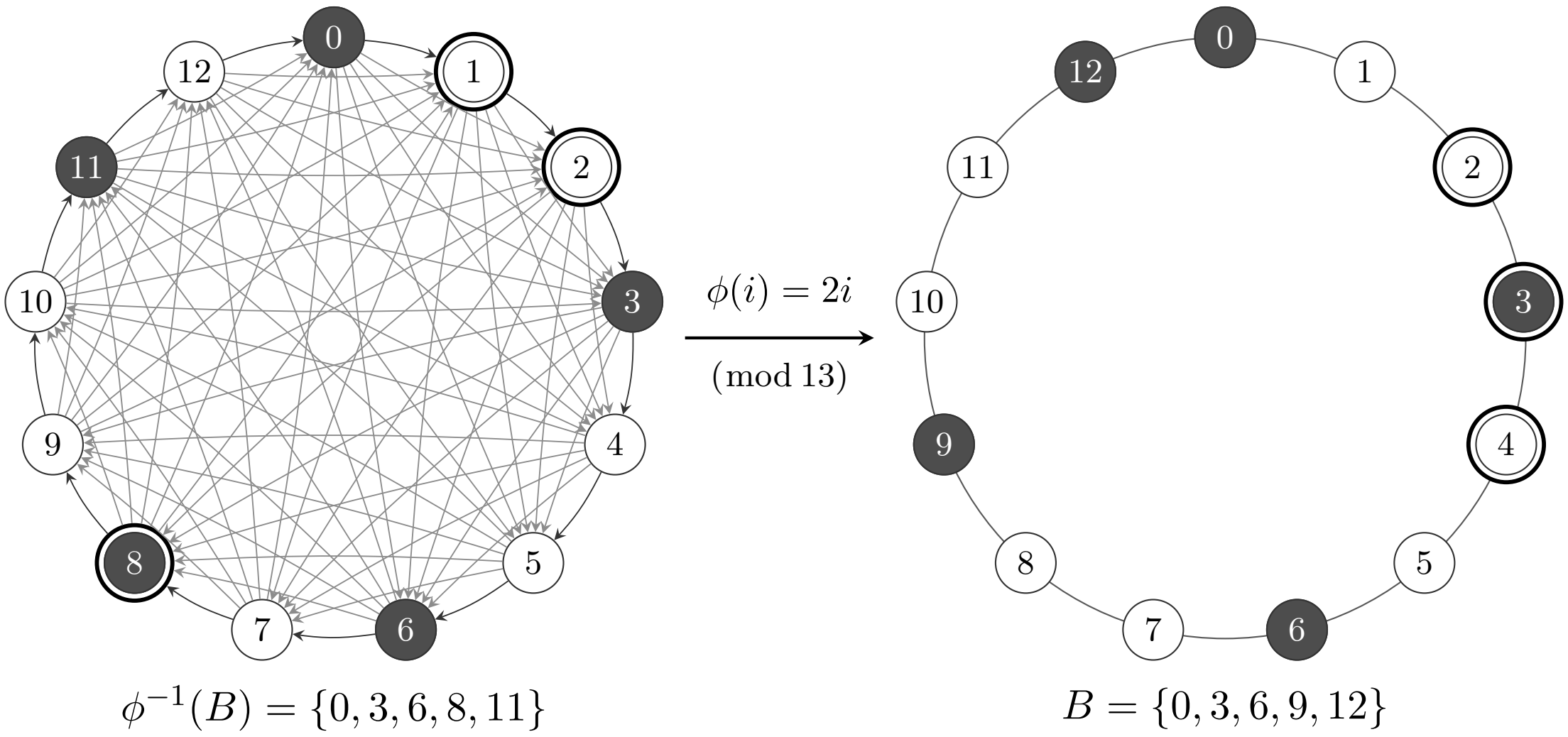

\centering
\carouselOrder
\caption{A metric basis of $R_{13}$ (left) and the corresponding
minimum dominating set of $C_{13}$ (right), both shaded.
The double circles mark the triple $\{1,8,2\}$ and its image
$\{2,3,4\}$, the closed neighbourhood of $3$ in $C_{13}$.}
\label{fig:order}
\end{figure}

This is the closed neighbourhood of $2i+1$ in $C_n$, consisting of
that vertex and its two neighbours. As $i$ ranges over $\Z_n$, so
does $2i+1$. Thus $S$ resolves $R_n$ if and only if $\phi(S)$ meets
every closed neighbourhood in $C_n$, which is precisely the condition
that $\phi(S)$ dominates $C_n$.
\end{proof}

\section{Consequences}\label{sec:consequences}

\begin{corollary}\label{cor:dim}
For every odd integer $n\geq 3$,
$\dim(R_n)=\gamma(C_n)=\lceil n/3\rceil$.
\end{corollary}
\begin{proof}
The first equality follows from Theorem~\ref{thm:carousel} since
$|\phi(S)|=|S|$. Each vertex of $C_n$ dominates itself and its two
neighbours, so fewer than $\lceil n/3\rceil$ vertices cannot dominate
all $n$ vertices. Conversely, let
\[
    B=\{3r : r\in\Z,\ 0\leq r<\lceil n/3\rceil\}.
\]
There are at most two vertices outside $B$ between successive
elements of $B$ in cyclic order, including across the gap back to $0$.
Hence $B$ dominates $C_n$, and $\phi^{-1}(B)$ is a metric basis of
$R_n$ (see Figure~\ref{fig:order}).
\end{proof}

\begin{corollary}\label{cor:bases}
For every odd integer $n\geq 3$, the number of metric bases of $R_n$ is
\[
\begin{cases}
3 & \text{if } n\equiv 0\pmod 3,\\[3pt]
\displaystyle\frac{n(n+5)}{6} & \text{if } n\equiv 1\pmod 3,\\[6pt]
n & \text{if } n\equiv 2\pmod 3.
\end{cases}
\]
\end{corollary}
\begin{proof}
By Theorem~\ref{thm:carousel}, the map $S\mapsto\phi(S)$ restricts to
a bijection between the metric bases of $R_n$ and the minimum
dominating sets of $C_n$. The latter were counted by
Yi~\cite[Theorem~4.1]{Yi}. For $n\equiv 1\pmod 3$, her formula $n(1+\tfrac12\lfloor n/3\rfloor)$
simplifies to $n(n+5)/6$.
\end{proof}

The correspondence in Theorem~\ref{thm:carousel} can also be expressed
as an identity between two graph polynomials. We extend the
\emph{resolving polynomial} $\beta$ defined by Ali et al.~\cite{ASH} to digraphs and recall the \emph{domination polynomial} $D$ of Alikhani and Peng~\cite{AP}.
For a digraph $H$ and an undirected graph $G$, these polynomials
are given by
\[
 \beta(H,x)=\sum_{S\text{ resolves }H} x^{|S|}
 \qquad\text{and}\qquad
 D(G,x)=\sum_{B\text{ dominates }G} x^{|B|}.
\]

\begin{corollary}\label{cor:polynomials}
For every odd integer $n\geq 3$,
\[
    \beta(R_n,x)=D(C_n,x).
\]
\end{corollary}
\begin{proof}
For each $r$, Theorem~\ref{thm:carousel} pairs the resolving sets
of $R_n$ of size $r$ bijectively with the dominating sets of $C_n$
of size $r$. Thus the coefficients of $x^r$ agree.
\end{proof}

The coefficient of $x^r$ in $D(C_n,x)$ thus counts the resolving sets
of $R_n$ of size $r$. To count them all, we evaluate the polynomial
at $x=1$. For this purpose, observe that $D(C_n,x)$ is precisely
the Lucas-type polynomial $L_{n,3}(x)$ of Charalambides. Indeed,
the recurrences in~\cite[Theorem~4.5]{AP} and~\cite[Theorem~2.1]{Ch}
coincide for $n\geq 4$, with the same initial polynomials
$x$, $2x+x^2$ and $3x+3x^2+x^3$ for $n=1,2,3$, respectively.

\begin{corollary}\label{cor:total}
Let $\alpha$ be the tribonacci constant, the real root of
$t^3-t^2-t-1=0$. For every odd integer $n\geq 5$, the number of
resolving sets of $R_n$ is $\lfloor\alpha^n+1/2\rfloor$.
\end{corollary}
\begin{proof}
Let $\lambda$ and $\overline{\lambda}$ be the other two roots.
The power sums $\alpha^n+\lambda^n+\overline{\lambda}^{\,n}$
satisfy the same tribonacci recurrence as $L_{n,3}(1)$ and have
the same first three values $1,3,7$ by Newton's identities.
Since $\alpha|\lambda|^2=1$ and $\alpha>1.8$, Corollary~\ref{cor:polynomials}
gives, for odd $n\geq 5$,
\[
    \bigl|\beta(R_n,1)-\alpha^n\bigr|
    =\bigl|\lambda^n+\overline{\lambda}^{\,n}\bigr|
    \leq 2\alpha^{-n/2}<\tfrac12. 
\]
Since $\beta(R_n,1)$ is an integer, it follows that
$\beta(R_n,1)=\lfloor\alpha^n+1/2\rfloor$.
\end{proof}

\section{Locating-dominating sets in carousel tournaments}\label{sec:ld}

By Theorem~\ref{thm:carousel}, if $S$ resolves $R_n$, then $\phi(S)$
dominates $C_n$. When does $S$ itself dominate $R_n$?

A \emph{locating-dominating set} of a digraph $D$ is a locating
set that also dominates $D$. Following Bellitto et al.~\cite{BBLP},
we denote the minimum size of such a set by $\gamma_{LD}(D)$.

Let $n=2k+1\geq 3$, with vertex labels taken modulo $n$. Recall that
locating sets and resolving sets coincide in $R_n$.

\begin{proposition}\label{prop:ld}\emergencystretch=3em
Every locating set of $R_n$ is locating-dominating except for
the $n$ distinct out-neighbourhoods $N^+(v)$, $v\in\Z_n$.
\end{proposition}
\begin{proof}
Fix $v\in\Z_n$. The image of its out-neighbourhood is
\[
    \phi(N^+(v))=2v+\{2,4,\ldots,2k\}.
\]
The positive even labels form an independent set in $C_n$.
They also dominate $C_n$, since each odd label is adjacent to
the next even label and $0$ is adjacent to $2k$. As translation
by $2v$ preserves adjacency, $\phi(N^+(v))$ is also an independent
dominating set. By Theorem~\ref{thm:carousel}, $N^+(v)$ is therefore
a locating set of $R_n$, but it does not dominate $v$.

To see that these are the only exceptions, let $S$ be a locating set
that fails to dominate $R_n$. Choose $v\notin S$ with
$N^-(v)\cap S=\varnothing$. Then $S\subseteq N^+(v)$, so
$\phi(S)\subseteq\phi(N^+(v))$. By Theorem~\ref{thm:carousel},
$\phi(S)$ dominates $C_n$. Since $\phi(N^+(v))$ is independent,
any vertex of $\phi(N^+(v))$ omitted from $\phi(S)$ would have
no neighbour in $\phi(S)$. Hence $\phi(S)=\phi(N^+(v))$, and
the injectivity of $\phi$ gives $S=N^+(v)$.

Finally, the $n$ sets $N^+(v)$ are distinct, since for $u\to v$ we have
$v\in N^+(u)\setminus N^+(v)$.
\end{proof}

\begin{corollary}\label{cor:ld}
For every odd integer $n\geq 3$,
\[
    \gamma_{LD}(R_n)=
    \begin{cases}
        \lceil n/3\rceil+1 & \text{if } n\in\{3,5\},\\
        \lceil n/3\rceil   & \text{if } n\geq 7.
    \end{cases}
\]
\end{corollary}
\begin{proof}
By Corollary~\ref{cor:dim}, a minimum locating set has size
$\lceil n/3\rceil$. For $n\geq 9$, this is less than $k$, so every
such set dominates $R_n$ by Proposition~\ref{prop:ld}.
For $n=7$, exactly seven of the fourteen metric bases counted in
Corollary~\ref{cor:bases} fail to dominate $R_7$.

For $n=3,5$, we have $\lceil n/3\rceil=k$ and there are exactly
$n$ metric bases by Corollary~\ref{cor:bases}. Hence they are all
of the form $N^+(v)$. None dominates $R_n$, but adjoining $v$ to
$N^+(v)$ gives a locating-dominating set of size $k+1$.
\end{proof}

Removing the contribution of the $n$ exceptional sets
from the polynomial in Corollary~\ref{cor:polynomials} gives
\[
    \sum_{S\text{ locating-dominating in }R_n} x^{|S|}
    =D(C_n,x)-nx^{(n-1)/2}.
\]
Setting $x=1$ and applying Corollary~\ref{cor:total}, we obtain
$\lfloor\alpha^n+1/2\rfloor-n$ locating-dominating sets for odd $n\geq 5$.

\section*{Acknowledgements}

The authors would like to thank Alex Herrero for his suggestions that led to a better definition of the metric dimension for tournaments and for the experimental results that motivated our main result.

The authors used ChatGPT (GPT-6.3, OpenAI) to revise the exposition and refine parts of the proofs. The authors verified all mathematical arguments and take full responsibility for the final manuscript.

\end{document}